\documentclass[12pt,a4paper]{article}
\usepackage{amsmath}    
\usepackage{amssymb}    
\usepackage{amsthm}     
\usepackage{graphics}   
\usepackage{graphicx}   

\usepackage{hyperref}
\hypersetup{
breaklinks,
colorlinks=true,
linkcolor=blue,
pdfborder = 0 0 0,
citecolor=blue,
urlcolor=blue}

\numberwithin{equation}{section}

\makeatletter\@twosidetrue\makeatother

\renewcommand{\phi}{\varphi}

\newcommand{\cG}{{\mathcal G}}

\newcommand{\cI}{{\mathcal I}}
\newcommand{\cJ}{{\mathcal J}}

\newcommand{\cL}{{\mathcal L}}

\newcommand{\eps}{\varepsilon}

\newcommand{\R}{\mathbb R}

\newtheorem{theorem}{Theorem}[section]
\newtheorem{lemma}[theorem]{Lemma}
\newtheorem{corollary}[theorem]{Corollary}

\theoremstyle{definition}
\newtheorem{definition}[theorem]{Definition}
\newtheorem{example}[theorem]{Example}
\newtheorem{remark}[theorem]{Remark}

\title{\Large\textbf{Symmetry versus Morse index for\\ semilinear Neumann problems}}
\author{\normalsize Antonio Greco\footnote
{Universit\`a degli Studi di Cagliari, Dipartimento di Matematica e informatica. Via Ospedale 72, I-09124 Cagliari, Italy. E-mail: {\tt greco@unica.it}}
\ and
Tobias Weth\footnote
{Goethe-Universit\"at Frankfurt, Institut f\"ur Mathematik.
Robert-Mayer Str.\ 10, D-60629 Frankfurt, Germany. E-mail: {\tt weth@math.uni-frankfurt.de}}
}

\date{}

\begin{document}

\belowdisplayshortskip = \belowdisplayskip

\paperwidth=210 true mm
\paperheight=297 true mm
\pdfpagewidth=210 true mm
\pdfpageheight=297 true mm

\pdfbookmark[2]{Title}{Title}
\maketitle

\pdfbookmark[2]{Abstract}{Abstract}
\begin{abstract}
We study symmetry breaking of low Morse index solutions of the semilinear Neumann problem
  $$
  -\Delta u = f(u) \quad \text{in $\Omega$,}\qquad \partial_\nu \, u = 0 \quad \text{on $\partial \Omega$}
  $$
  in convex, bounded, symmetric domains. In particular we show that if both $\Omega \subset \R^n$ and a solution $u$ of this problem are symmetric with respect to coordinate permutations and coordinate reflections, then $u$ has Morse index greater than or equal to $n+1$. Radial solutions in an $n$-dimensional ball are a special case which provides a counterpart of a classical result of Aftalion and Pacella for the corresponding Dirichlet problem. The results are obtained as a consequence of a more general theorem concerning domains with convenient group symmetries. The case of origin symmetry in $n$ dimensions is considered separately.
\end{abstract}

{\renewcommand{\baselinestretch}{0}
\tableofcontents}

\section{Introduction}

Let $\Omega$ be a convex, bounded domain of class~$C^{2,\alpha}$ in~$\mathbb R^n$, $n \ge
2$.
For a given function $f \in C^1(\mathbb R)$ we consider any bounded, weak solution~$u \in H^1(\Omega) \cap L^\infty(\Omega)$ of the
semilinear equation
\begin{equation}\label{semilinear-equation}
-\Delta u = f(u)
\end{equation}
satisfying the Neumann boundary condition $\partial u / \partial \nu =
0$ on~$\partial \Omega$, where $\nu$ denotes the outer normal: as usual, we mean that the equality
\[
\int_\Omega
\Big\{
\nabla u(x) \cdot \nabla w(x) - f(u(x)) \, u(x) \, w(x)
\Big\} \, dx = 0
\]
holds for every test function $w \in H^1(\Omega)$. Note that $w$ is not required to vanish at~$\partial \Omega$. Thus, any solution $u \in H^1(\Omega) \cap L^\infty(\Omega)$ is a critical point of the functional
\[
E(v)
=
\int_\Omega
\Big\{
\textstyle \frac1{\, 2 \,} \, |\nabla v(x)|^2 - F(v(x))
\Big\} \, dx
\]
where $F(t) = \int_0^t f(s) \, ds$.
This functional is well
defined over $H^1(\Omega) \cap L^\infty(\Omega)$ and twice
differentiable. Its second differential at any point~$u \in
H^1(\Omega) \cap L^\infty(\Omega)$ is the bilinear form $E''_u(v,w)$
given by
\begin{equation}\label{bilinear}
E''_u(v,w)
=
\int_\Omega
\Big\{
\nabla v(x) \cdot \nabla w(x) - f'(u(x)) \, v(x) \, w(x)
\Big\} \, dx \qquad \text{for $v,w \in H^1(\Omega)$.}
\end{equation}
We define
$$
Q_u(v) = E''_u(v,v), \qquad v \in H^1(\Omega)
$$
for shortness. Concerning regularity, standard results show that any weak solution $u \in H^1(\Omega) \allowbreak \cap L^\infty(\Omega)$ of equation~(\ref{semilinear-equation}) belongs to the class $C^{3,\alpha}_{\rm loc}(\Omega) \cap C^{2,\alpha}(\overline \Omega)$. Furthermore, the partial derivatives
 $u_i = \partial u /\partial x_i \in C^{2,\alpha}_{\rm loc}(\Omega) \cap C^{1,\alpha}(\overline \Omega)$ satisfy
\begin{equation}\label{linearized}
-\Delta u_i = f'(u) \, u_i \quad\mbox{in $\Omega$.}
\end{equation}
Multiplying both sides of~(\ref{linearized}) by a function $\phi \in C^1(\overline \Omega)$ and integrating by parts, we obtain
\[
E''_u(u_i,\phi)= \int_{\partial \Omega}
\phi \, \frac{\, \partial u_i \,}{\, \partial \nu \,} \, d\sigma \qquad \text{for all $\phi \in C^1(\overline \Omega)$.}
\]
This yields, in particular, the useful representation
\begin{equation}\label{representation}
Q_u(u_i)
=
\int_{\partial \Omega}
u_i \, \frac{\, \partial u_i \,}{\, \partial \nu \,} \, d\sigma
.
\end{equation}
Note, further, that $Q_u(v)$ is the numerator of the Rayleigh quotient
$$
R_u(v)
=
\frac
{\, \displaystyle \int_\Omega
\Big\{
|\nabla v(x)|^2 - f'(u(x)) \, v^2(x)
\Big\} \, dx \,}
{\, \displaystyle \int_\Omega
v^2(x) \, dx \,}
$$%
whose (suitably constrained) extremal values are the eigenvalues of
the linear operator
\begin{equation}
  \label{eq:def-L-u}
L_{u \,} v = -\Delta v - f'(u) \, v.
\end{equation}
The (Neumann) Morse index of a solution~$u$ of~(\ref{semilinear-equation}) is the number $m^N(u)$ of negative eigenvalues of the operator~$L_u$
in~$H^1(\Omega)$, counted with their multiplicity. Similarly, the
(Dirichlet) Morse index of any solution~$u$ of~(\ref{semilinear-equation})
is the number $m^D(u)$ of negative eigenvalues of the operator~$L_u$
in~$H^1_0(\Omega)$, counted with their multiplicity. By Poincar\'e's
min-max characterization of the eigenvalues \cite[Theorem~1.42, (iii)]{Damascelli-Pacella} it follows that if $\lambda^N_k(u)$
(respectively, $\lambda^D_k(u)$) denotes the $k$-th eigenvalue of the
operator~$L_u$ in~$H^1(\Omega)$ (respectively, in~$H^1_0(\Omega)$)
then $\lambda^N_k(u) \le \lambda^D_k(u)$ (see also
\cite[Theorem~1, p.~408]{Courant-Hilbert} and
\cite[Example 11.13]{Helffer}). Consequently, we may write
$$
m^N(u) \ge m^D(u)
.
$$%
In~\cite[Theorem~2]{Casten-Holland} as well as
in~\cite[Theorem~5.1]{Matano} the authors prove, in particular, that
if $\Omega$ is a smooth, convex, bounded domain and there exists a
sufficiently smooth, nonconstant solution~$u$ of the Neumann
problem
\begin{equation}\label{Neumann-problem}
\begin{cases}
-\Delta u = f(u) &\mbox{in $\Omega$,}
\cr\noalign{\medskip}
\displaystyle\frac{\, \partial u \,}{\, \partial \nu \,} = 0
&\mbox{on $\partial \Omega$}
\end{cases}
\end{equation}
then $m^N(u) \ge 1$. The motivation
comes from the analysis of the stability of stationary solutions of
the parabolic equation $\partial u/\partial t = \Delta u + f(u)$, and
the result is stated without involving the Morse index (see
also~\cite{Bardos-Matano-Smoller}). For the reader's convenience we rephrase the statement in Theorem~\ref{quotation}. Note that the convexity of the domain is
essential for the result to hold: to this purpose see~\cite[\S6]{Matano}.

In~\cite{Aftalion-Pacella}, instead, the authors consider the
semilinear Dirichlet problem
\begin{equation}
  \label{eq:Aft-Pac-Dirichlet}
\begin{cases}
-\Delta u = f(u) &\mbox{in $\Omega$,}
\cr\noalign{\medskip}
u = 0 &\mbox{on $\partial \Omega$}
\end{cases}
\end{equation}
where $\Omega$
is either a ball or an annulus in~$\mathbb R^n$, $n \ge 2$, and $f \in
C^1(\mathbb R)$ satisfies $f(0) \ge 0$: in Theorem~1.1 they prove that
\textit{any radial, sign-changing solution has (Dirichlet) Morse index
  not less than $n + 1$}.

In the present paper we prove a counterpart of this result for the case of Neumann boundary conditions. More precisely, we prove that \textit{any radial, nonconstant
  solution of the Neumann problem\/~{\rm(\ref{Neumann-problem})} in
  the ball has Morse index\/ $m^N(u) \ge n + 1$} (see Example~\ref{pi-2-rotational}).

More generally, we complement~\cite[Theorem~2]{Casten-Holland} and~\cite[Theorem~5.1]{Matano} with stronger lower Morse index bounds in a $G$-invariant setting, where $G \subset SO(n)$ is a suitable subgroup, see Section~\ref{sec:more-gener-fram} below. The setting includes the case when $\Omega$ is a convex domain of class~$C^{2,\alpha}$, invariant with respect to the group $G$ generated by coordinate reflections and coordinate permutations. In this case, we
prove in Corollary~\ref{coordinate-permutation-reflection-theorem}
that \textit{any $G$-invariant nonconstant solution of the Neumann
  problem\/~{\rm(\ref{Neumann-problem})} in\/~$\Omega$ has Morse index
  $m^N(u) \ge n+1$}.

For the proof of our main result given in Theorem~\ref{general-G-invariant} and Theorem~\ref{origin-symmetric-domain} below, we cannot follow the approach of~\cite{Aftalion-Pacella}. In fact, while directional derivatives of a solution $u$ of (\ref{semilinear-equation}) solve the associated linear equation independently of which boundary conditions are assumed, their shape and nodal structure change when passing from a solution $u$ of (\ref{eq:Aft-Pac-Dirichlet}) to a solution of (\ref{Neumann-problem}). Moreover, as in ~\cite{Casten-Holland} and~\cite{Matano}, the key task in the Neumann setting is to estimate the boundary integrals on the right hand side of (\ref{representation}).

Our approach starts with a refinement of a fundamental pointwise estimate from~\cite{Casten-Holland} and~\cite{Matano}, see Lemma~\ref{C2} below. We use this refined estimate together with orthogonality properties of partial derivatives in a $G$-invariant setting, the min-max characterization of Neumann eigenvalues of the operator $L_u$ in (\ref{eq:def-L-u}), and the boundary unique continuation principle for solutions to linear second order elliptic problems.

\section{A pointwise boundary estimate in convex domains}

In this section we prove, under less restrictive assumptions, the following refinement of the fundamental pointwise estimate given in~\cite[Lemma~5.3]{Matano} (see also formula~(8)
of~\cite{Casten-Holland}).

\begin{lemma}\label{C2}
Let\/ $\Omega$ be a convex domain of class\/~$C^2$ in\/~$\mathbb R^n$,
$n \ge 2$, and let\/ $u \in C^2(\overline \Omega)$ satisfy $\partial u
/ \partial \nu = 0$ on~$\partial \Omega$. At every boundary point where $\nabla u \ne 0$ the directional curvature $\kappa_{\nabla u}$ is well defined, and we have
\begin{equation}\label{eq:directional-inequality}
\frac1{\, 2 \,}
\,
\frac\partial{\, \partial \nu \,} \, |\nabla u|^2 
= \nabla u \cdot \frac\partial{\, \partial \nu \,}\nabla u 
=
{} -
\kappa_{\nabla u} \, |\nabla u|^2 \le 0
.
\end{equation}
\end{lemma}

\begin{proof}
We fix $x_0 \in \partial \Omega$ with $\nabla u(x_0) \ne 0$, and show that
\begin{equation}\label{eq:convex-domains-sufficient}
\nabla u (x_0) \cdot \Bigl( \frac\partial{\, \partial \nu \,} \, \nabla u\Bigr)(x_0) = {} - \kappa_{\nabla u} \, |\nabla u(x_0)|^2.
\end{equation}
The assumption $\nu \cdot \nabla u = \partial u / \partial \nu = 0$
on~$\partial \Omega$ implies that the gradient of~$u$ is tangent to
the boundary. Letting $\tau = \nabla u(x_0)$, for shortness,
we choose the coordinate frame $(e_1, \ldots, e_n)$ in such a way that
$\tau = |\tau| \, e_1$ and $\nu(x_0) = -e_n$: thus, the
boundary~$\partial \Omega$ is locally the graph of a convex function
$x_n = g(x')$ of class~$C^2$ with respect to $x' = (x_1, \ldots, x_{n
  - 1})$ and stationary at~$x_0'$. 

Let
 $\nabla'$ denote the gradient operator with respect to~$x'$. Since the vector $(\nabla' g, \, -1)$ is orthogonal to the graph of~$g$,
we have $0 = (\nabla' g, \, -1) \cdot \nabla u = \nabla' g \cdot \nabla' u - u_n$,
and therefore
\[
u_n(x',g(x')) = \nabla' g(x') \cdot \nabla' u(x',g(x'))
\]
in a neighborhood of~$x_0'$: this is formula~(10)
of~\cite{Casten-Holland}.
By differentiating both sides with respect to $x_1'$, and since $\nabla' g(x_0) = 0$ and $\nabla' u(x_0) = |\nabla u(x_0)| \, e_1$, we obtain
\begin{align}
\nonumber
u_{n1}(x_0) &= g_{11}(x_0') \, |\nabla u(x_0)|
\\
\noalign{\medskip}
\label{u_1n}
&= \kappa_{\nabla u(x_0)} \, |\nabla u(x_0)|.
\end{align}
On the other side, the mixed derivative $u_{1n}(x_0) = u_{n1}(x_0)$ may
also be obtained as follows:
$$
u_{1n}(x_0)
=
\lim_{t \to 0^+}
\frac{\, u_1(x_0 + t \, e_n) \,}t
=
\lim_{t \to 0^+}
\frac{\, u_1(x_0 - t \, \nu(x_0)) \,}t
=
{}-\Bigl(\frac\partial{\, \partial \nu \,} \, u_1\Bigr)(x_0)
.
$$%
Since $u_1 = e_1 \cdot \nabla u$ in~$\overline \Omega$ and $\nabla u(x_0) = \tau= |\tau| \, e_1$, by comparing the equality above with~(\ref{u_1n}) we deduce
\begin{align*}
\kappa_{\nabla u(x_0)} \, |\nabla u(x_0)|^2
&=\!
{}-|\tau| \, \Bigl(\frac\partial{\, \partial \nu \,} \, u_1\Bigr)(x_0)
=
{}-|\tau| \, \Bigl(\frac\partial{\, \partial \nu \,} \, (e_1 \cdot \nabla u)\Bigr)(x_0)\\
\noalign{\medskip}
&= {} - \tau \cdot \Bigl(\frac\partial{\, \partial \nu \,} \, \nabla u\Bigr)(x_0)
= {} - \nabla u(x_0) 
 \cdot \Bigl(\frac\partial{\, \partial \nu \,} \, \nabla u\Bigr)(x_0),
\end{align*}
as claimed in (\ref{eq:convex-domains-sufficient}).
\end{proof}

\begin{remark}\label{kappa-m-remark}
\begin{itemize}
\item[(i)] In the special case when $\Omega = B_1(0)$ we have $\kappa_{\nabla u} = 1$ whenever $\nabla u \ne 0$, and we obtain
\[
\nabla u \cdot \frac\partial{\, \partial \nu \,} \, \nabla u
= {} - |\nabla u|^2,
\]
as noted \cite[Lemma~5.1]{Girao-Weth}. The same equality obviously holds when $\nabla u = 0$.
\item[(ii)] If $\kappa_m(x)$ denotes the minimum of the principal curvatures at $x \in \partial \Omega$, we have $\kappa_m(x) \ge 0$ for all $x \in \partial \Omega$ by convexity. From~(\ref{eq:directional-inequality}) it follows that at every boundary point we may write
\begin{equation}\label{eq:convex-domains-general-inequality}
\frac1{\, 2 \,}
\,
\frac\partial{\, \partial \nu \,} \, |\nabla u|^2 
= \nabla u \cdot \frac\partial{\, \partial \nu \,}\nabla u 
\le
-
\kappa_m \, |\nabla u|^2 \le 0
\end{equation}
regardless of the positivity of $|\nabla u|$, because the inequalities in~(\ref{eq:convex-domains-general-inequality}) hold trivially whenever $\nabla u = 0$.
\item[(iii)] If\/ $\Omega$ is bounded, there exists at least one point $x_0 \in \partial \Omega$ with $\kappa_m(x_0)>0$. Indeed, it suffices to choose $R > 0$ minimal with $\Omega \subset B_R(0)$ and $x_0 \in \partial \Omega \cap \partial B_R(0)$, to see that $\kappa_m(x_0) \ge 1/R$.
\item[(iv)] The function $\kappa_m \colon \partial \Omega \to [0,\infty)$, being the minimum of the principal curvatures, is continuous. Therefore if $\Omega$ is bounded then $\kappa_m >0$ on a nonempty relatively open subset of~$\partial \Omega$.
\end{itemize}
\end{remark}

We end this section with the observation that Lemma~\ref{C2} allows us to rephrase Theorem~2 of~\cite{Casten-Holland} as follows:

\begin{theorem}[{\cite[Theorem~2]{Casten-Holland}}]
\label{quotation}
Let\/~$\Omega$ be a convex, bounded\/ $C^{2,\alpha}$-domain in\/~$\mathbb R^n$, $n \ge 2$. Moreover, let $u \in H^1(\Omega) \cap L^\infty(\Omega)$ be a nonconstant solution of the Neumann problem\/~{\rm(\ref{Neumann-problem})}. Then $m^N(u) \ge 1$. The result also holds if\/ $n = 1$ and\/ $\Omega$ is an interval.
\end{theorem}

\noindent The proof goes exactly the same way as in the cited reference (see also~\cite[Theorem~5.1]{Matano}).

\section{Discrete rotational symmetries}
\label{sec:more-gener-fram}

\begin{figure}[ht]
\centering
\includegraphics[scale=0.6]{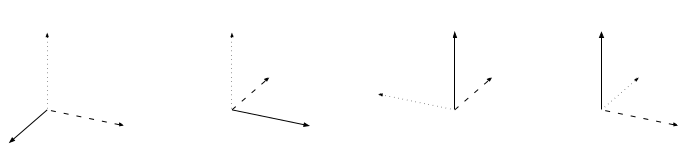}
\caption{The subsequent rotations $A_{12}$, $A_{23}$ and $A_{21}$ yield the rotation $A_{13}$}
\label{axes}
\end{figure}

In this section we consider domains which are invariant with respect to a subgroup $G \subset \cG_p(n)$, where $\cG_p(n)$ denotes the group of {\em orientation preserving signed coordinate permutations}, i.e., the (finite) subgroup of $SO(n)$ of linear maps $A \in \cL(\R^n)$ of the form
$$
A(x) = (\eps_1 \, x_{\pi_1},\dots, \eps_n \, x_{\pi_n}).
$$
Here $x = (x_1,\dots,x_n)$ and $\pi \colon i \mapsto \pi_i$ is a permutation of the set $\{\, 1,\dots,n
\,\}$. The signs $\eps_i \in \{\, \pm 1 \,\}$ for $i=1,\dots,n$ are
chosen such that the matrix~$M$ of the map~$A$ satisfies $\det M = 1$.
For $i,j \in \{\, 1, \ldots, n \,\}$ we define
\begin{equation}\label{generated}
A_{ij}(x) =
\begin{cases}
x, &\mbox{if $i = j$;}
\\
\noalign{\medskip}
(x_1,\dots,x_{i-1}, \, -x_j, \,
x_{i+1},\dots,x_{j-1}, \, x_i, \, x_{j+1},\dots,x_n),
&\mbox{if $i \ne j$.}
\end{cases}
\end{equation}
It is easy to see that $\cG_p(n)$ is
generated by the linear maps $A_{ij}$ for $i \ne j$,
which correspond to rotations of angle $\pi/2$ in the $x_i x_j$-plane.
Letting $e_1,\dots,e_n$ denote the coordinate vectors, the map
$A_{ij}$ is characterized by $A_{ij}(e_i) = e_j$, $A_{ij}(e_j) =
-e_i$, and $A_{ij}(e_k) = e_k$ for all $k \not \in \{\, i,j \,\}$. It is immediate to see that $A_{ji} \, A_{ij} = I$ (the identity map), hence
\begin{equation}\label{inverse}
A_{ij}^{-1} = A_{ji}
.
\end{equation}
Consequently, if we denote by $M_{ij}$ the coefficient matrix of the
map $A_{ij}$, the transposed matrix $M^T_{ij}$ satisfies $M^T_{ij}
= M^{-1}_{ij} = M_{ji}$.
Note, further, that the generators $A_{ij}$ are not free: indeed, we have
\begin{equation}\label{ijk}
A_{ik} = A_{ji} \, A_{jk} \, A_{ij}
.
\end{equation}
The equality above is readily checked by applying both sides to~$e_i$,
then to~$e_j$ and~$e_k$. For instance, we have $A_{ik} \, e_i = e_k$
and $A_{ji} \, A_{jk} \, A_{ij} \, e_i = A_{ji} \, A_{jk} \, e_j =
A_{ji} \, e_k = e_k$ (see Fig.~\ref{axes})

\noindent A set of free generators of $\cG_p(n)$ is provided, for instance, by $A_{i,i+1}$ for $i=1,\ldots, n-1$.

\begin{definition}
For a given subgroup $G \subset \cG_p(n)$, we call two indices $i,j \in \{1,\dots,n\}$ {\em $G$-connected\/} if $A_{ij} \in G$.
\end{definition}
Since $A_{ii} = I$, we obviously have that
$G$-connectedness is a reflexive relation. Furthermore it is symmetric by~(\ref{inverse}), and transitive by~(\ref{ijk}).

\begin{definition}
We call a set $S \subset \{1,\dots,n\}$ {\em maximally $G$-connected}
if every two elements $i,j \in S$ are $G$-connected and no element of
$S$ is connected to an element in $\{1,\dots,n\} \setminus S$.
\end{definition}
Hence, by definition, $S$ is an equivalence class with respect to the
equivalence relation of~$G$-connectedness. Therefore we can write the
set $\{1,\dots,n\}$ as a disjoint union of maximally $G$-connected
subsets $S_1,\dots,S_\alpha$. We then let $k_G$ denote the minimal
cardinality of these maximally $G$-connected subsets, i.e.,
\[
k_G := \min \big\{\, |S|\::\: \text{$S \subset \{1,\dots,n\}$ is maximally $G$-connected} \,\big\}.
\]
Our main result reads as follows.

\begin{theorem}\label{general-G-invariant}
Let $G \subset \cG_p(n)$ be a subgroup with $k_G \ge 2$, and
let\/~$\Omega$ be a convex, bounded,
$G$-invariant $C^{2,\alpha}$-domain. Moreover, let $u \in H^1(\Omega) \cap L^\infty(\Omega)$ be a nonconstant $G$-invariant solution of the
Neumann problem\/~{\rm(\ref{Neumann-problem})}.

Then $m^N(u) \ge k_G+1$.
\end{theorem}

Before proving this theorem, we point out important examples.

\begin{corollary}\label{G-p-ninvariance-theorem}
Let $N \ge 2$ and $\Omega$ be a convex, bounded $\cG_p(n)$-invariant $C^{2,\alpha}$-domain, and let $u \in H^1(\Omega) \cap L^\infty(\Omega)$ be a nonconstant $\cG_p(n)$-invariant solution of the Neumann problem\/~{\rm(\ref{Neumann-problem})}. Then $m^N(u) \ge n+1$.
\end{corollary}

\begin{proof}
  We apply Theorem~\ref{general-G-invariant} to $G= \cG_p(n)$, noting that $k_G=n$ in this case. Hence Theorem~\ref{general-G-invariant} implies that $m^N(u) \ge n+1$, as claimed.
\end{proof}

\begin{corollary}\label{coordinate-permutation-reflection-theorem}
Let\/ $\Omega$ be a convex, bounded
$C^{2,\alpha}$-domain which is invariant under coordinate permutations and
under reflections at coordinate hyperplanes. Moreover, let $u \in H^1(\Omega) \cap L^\infty(\Omega)$ be a nonconstant solution of
the Neumann problem\/~{\rm(\ref{Neumann-problem})} which is invariant
under coordinate permutations and under reflections at coordinate
hyperplanes. Then $m^N(u) \ge n+1$.
\end{corollary}

\begin{proof}
The invariance under coordinate permutations and under reflections
implies, in particular, $G$-invariance with respect to the group
$G=\cG_p(n)$. Hence the result follows from Corollary~\ref{G-p-ninvariance-theorem}.
\end{proof}

\begin{example}\label{pi-2-rotational}
  \begin{itemize}
  \item[(i)] The geometrical assumptions in Corollary~\ref{coordinate-permutation-reflection-theorem} are satisfied if $\Omega = B_R(0)$ for some $R>0$, and $u$ is radial.
  \item[(ii)] Corollary~\ref{G-p-ninvariance-theorem} also applies to domains which are not symmetric with respect to any reflection. In the planar case $n = 2$, it is enough that the domain~$\Omega$ is invariant under a rotation with angle $\pi/2$, and $u$ has the same rotational invariance. For example, $\Omega$ could be a rounded version of an irregular convex octagon given as the convex hull of two concentric squares of different sizes rotated  relative to each other by an angle which is not a multiple of $\pi/4$. Similarly, a rounded version of a snub cube in $\R^3$ is $\cG_p(n)$-invariant but has no reflection symmetry.
  \end{itemize}
\end{example}

We also have the following corollary.

\begin{corollary}
Let\/ $k_1,\dots,k_j \in \{2,\dots,n\}$ satisfy\/ $k_1+ \dots+k_j=n$, and
consider the group $G = \cG_p(k_1)\times \dots \times \cG_p(k_j) \subset SO(n)$. Moreover, let \/~$\Omega$ be a convex, bounded, $G$-invariant $C^{2,\alpha}$-domain, and let $u \in H^1(\Omega) \cap L^\infty(\Omega)$ be a nonconstant $G$-invariant solution of the Neumann
problem\/~{\rm(\ref{Neumann-problem})}.

Then $m^N(u) \ge \min \{k_1,\dots,k_j\} +1$.
\end{corollary}

\begin{proof}
By assumption it follows that $k_G := \min \{\, k_1,\dots,k_j \,\}\ge 2$, and therefore Theorem~\ref{general-G-invariant} implies the claim.
\end{proof}

For the purpose of proving Theorem~\ref{general-G-invariant}, we fix a
subgroup $G \subset \cG_p(n)$ and a convex,
bounded, $G$-invariant $C^{2,\alpha}$-domain $\Omega$. Recall that we are assuming $u \in H^1(\Omega) \cap L^\infty(\Omega)$ to be a $G$-invariant weak
solution of (\ref{Neumann-problem}) for some $f \in C^1(\R)$. As mentioned in the introduction, we may use the representation~(\ref{representation}).

If two indices $i,j \in \{1,\dots,n\}$ are $G$-connected, we may, using (\ref{generated}), differentiate
both sides of the equality $u(x)= u(A_{ij}(x))$, which holds by
assumption. We obtain
\begin{equation}\label{eq:u-i-A-ij}
u_i(x) = u_j(A_{ij}(x)),
\qquad
u_j(x) = -u_i(A_{ij}(x)).
\end{equation}
In particular, this implies that
\begin{equation}\label{eq:u-i-A-ij-if-and-only-if}
u_i \equiv 0 \quad \text{in $\Omega$} \qquad \text{if and only if}\qquad u_j \equiv 0 \quad \text{in $\Omega$.}
\end{equation}

A key role in our proof will be played by the following orthogonality property. Recall that $G$-connectedness splits the set $\{\, 1, \ldots, n \,\}$ into equivalence classes $S_1, \ldots, S_\alpha$ satisfying $|S_\kappa| \ge k_G \ge 2$ for $\kappa = 1, \ldots, \alpha$.

\begin{lemma}\label{orthogonal-general-G}
Let\/ $G$, $\Omega$, $u$ and~$f$ be as above, and
pick two different\/ $G$-connected indices $i,j \in S_\kappa$ for some $\kappa \in \{\, 1,\dots,\alpha \,\}$. Then
\begin{equation}\label{eq:q-u-orth-general-G}
  E_u''(u_i,u_j)= \int_{\Omega}u_i(x) \, u_j(x) \,dx = 0
\end{equation}
and
\begin{equation}\label{eq:q-u-equal-general-G}
  Q_u(u_i)= Q_u(u_j).
\end{equation}
\end{lemma}

\begin{proof}
Differentiating~(\ref{eq:u-i-A-ij}) yields
\begin{align}
\label{chain-1}
\nabla u_i (x) &=\phantom{-} \nabla_{\! x} \, u_j(A_{ij}(x))
=\phantom{-} M_{ij}^T \, \nabla u_j(A_{ij}(x)) =\phantom{-} M_{ji} \, \nabla u_j(A_{ij}(x)),
\\
\noalign{\medskip}
\label{chain-2}
\nabla u_j (x) &= -\nabla_{\! x} \, u_i(A_{ij}(x))
= -M_{ij}^T \, \nabla u_i(A_{ij}(x))=- M_{ji} \, \nabla u_i(A_{ij}(x)).
\end{align}
Here we consider $\nabla u_i, \nabla u_j$ as a column vectors, so that
the left product by an $n \times n$ matrix is well defined. By
applying the change of variable $x \mapsto A_{ij}(x)$ (which is in
fact a rotation), we have, using (\ref{eq:u-i-A-ij}),
\begin{align*}
&\int_{\Omega}u_i(x) \, u_j(x)\,dx =    \int_{\Omega}u_i(A_{ij}(x)) \,
u_j(A_{ij}(x))\,dx = -    \int_{\Omega}u_i(x) \, u_j(x)\,dx,\\
\noalign{\medskip}
&\int_{\Omega}f'(u(x)) \, u_i(x) \, u_j(x)\,dx =
\int_{\Omega}f'(u(A_{ij}(x))) \, u_i(A_{ij}(x)) \, u_j(A_{ij}(x))\,dx\\
&\qquad \qquad \qquad \qquad\qquad \quad = -    \int_{\Omega}f'(u(x))
\, u_i(x) \, u_j(x)\,dx
\end{align*}
and, using (\ref{chain-1}) and (\ref{chain-2}), 
\begin{align*}
\int_{\Omega}\nabla u_i(x) \cdot \nabla u_j(x)\,dx &=  -
\int_{\Omega}( M_{ji} \, \nabla u_j(A_{ij}(x))) \cdot (M_{ji} \, \nabla u_i(A_{ij}(x)))\,dx\\
\noalign{\medskip}
&=  - \int_{\Omega} \nabla u_j(A_{ij}(x)) \cdot  \nabla u_i(A_{ij}(x))\,dx=- \int_{\Omega}\nabla u_i(x) \cdot \nabla u_j(x)\,dx,
\end{align*}
which imply (\ref{eq:q-u-orth-general-G}).\\
We also see, again by the change of variable $x \mapsto A_{ij}(x)$, that
$$
\int_{\Omega}f'(u(x)) \, u_i^2(x)\,dx = \int_{\Omega}f'(u(A_{ij}(x)))
\, u_i^2(A_{ij}(x))\,dx =  \int_{\Omega}f'(u(x)) \, u_j^2(x)\,dx
$$
and
\begin{align*}
\int_{\Omega}|\nabla u_i(x)|^2\,dx &=   \int_{\Omega}| M_{ji} \, \nabla u_j(A_{ij}(x))|^2\,dx=   \int_{\Omega}|\nabla u_j(A_{ij}(x))|^2\,dx = \int_{\Omega}|\nabla u_j(x))|^2\,dx,
\end{align*}
which imply (\ref{eq:q-u-equal-general-G}).
\end{proof}

\begin{lemma}\label{orthogonal-invariant}
If, in addition to the assumptions of Lemma~\ref{orthogonal-general-G}, a function $\varphi \in C^1(\overline \Omega)$ is given with $\varphi(A_{ij}(x)))=\varphi(x)$ for $x \in \Omega$, then
\begin{equation}\label{eq:q-u-orth-general-G-varphi}
  E_u''(u_i,\varphi)=E_u''(u_j,\varphi)= \int_{\Omega}u_i(x) \,
  \varphi(x) \,dx=\int_{\Omega}u_j(x) \, \varphi(x) \,dx = 0.
\end{equation}
\end{lemma}

\begin{proof}
We use the identities~(\ref{eq:u-i-A-ij}), and twice the change of variable $x \mapsto A_{ij}(x)$ to see that
\begin{align*}
\int_{\Omega}u_j(x) \, \varphi(x)\,dx &=
\int_{\Omega}u_j(A_{ij}(x)) \, \varphi(A_{ij}(x))\,dx =
\int_{\Omega}u_i(x) \, \varphi(x)\,dx\\
\noalign{\medskip}
&= \int_{\Omega}u_i(A_{ij}(x)) \, \varphi(A_{ij}(x))\,dx = -
\int_{\Omega}u_j(x) \, \varphi(x)\,dx,
\end{align*}
which implies
$$
\int_{\Omega}u_i(x) \, \varphi(x) \,dx \, =\int_{\Omega}u_j(x) \, \varphi(x) \,dx = 0.
$$
In the same way, we see that
$$
\int_{\Omega}f'(u(x)) \, u_i(x) \, \varphi(x) \,dx \, =\int_{\Omega}f'(u(x)) \, u_j(x) \, \varphi(x) \,dx = 0.
$$
Now we consider $\nabla u_i, \nabla u_j$ and $\nabla \varphi$ as a column vectors, so that the left
product by an $n \times n$ matrix is well defined. Since
$$
\nabla \phi(x)= \nabla_{\! x} \, \phi(A_{ij}(x)) = M_{ij}^T \, \nabla \phi(A_{ij}(x)) = M_{ji} \, \nabla \phi(A_{ij}(x))
$$
and by~(\ref{chain-1})-(\ref{chain-2}), we have
\begin{align*}
&\int_{\Omega}\nabla u_i(x) \cdot \nabla \varphi(x)\,dx =
\int_{\Omega}( M_{ji} \, \nabla u_j(A_{ij}(x))) \cdot (M_{ji} \, \nabla \phi(A_{ij}(x))))\,dx\\
\noalign{\medskip}
&= \int_{\Omega}( M_{ji} \, \nabla u_j(x)) \cdot (M_{ji} \, \nabla \phi(x))\,dx =  \int_{\Omega} \nabla u_j(x) \cdot \nabla \phi(x)\,dx\\
\noalign{\medskip}
&= - \int_{\Omega}( M_{ji} \, \nabla u_i(A_{ij}(x))) \cdot (M_{ji} \, \nabla \phi(A_{ij}(x))))\,dx=- \int_{\Omega}( M_{ji} \, \nabla u_i(x)) \, \cdot (M_{ji} \, \nabla \phi(x))\,dx\\
\noalign{\medskip}
& = - \int_{\Omega} \nabla u_i(x) \cdot \nabla \phi(x)\,dx,
\end{align*}
and therefore
$$
\int_{\Omega}\nabla u_i(x) \cdot \nabla \varphi(x)\,dx =   \int_{\Omega}\nabla u_j(x) \cdot \nabla \varphi(x)\,dx =0.
$$
Hence (\ref{eq:q-u-orth-general-G-varphi}) follows.
\end{proof}

We may now complete the proof of Theorem~\ref{general-G-invariant}.

\begin{proof}[Proof of Theorem~\ref{general-G-invariant}]
We sum~(\ref{representation}) over~$i$ and apply~(\ref{eq:convex-domains-general-inequality})
to find
\begin{equation}\label{C}
\sum_{i = 1}^n Q_u(u_i) =
\int_{\partial \Omega}
\nabla u
\cdot
\frac\partial{\, \partial \nu \,} \, \nabla u \, d\sigma
\le
-
\int_{\partial \Omega}
\kappa_m(x) \, |\nabla u|^2 \, d\sigma =: C \le 0
\end{equation}
where $\kappa_m \colon \partial \Omega \to [0,\infty)$ is the minimum of the principal curvatures. As mentioned before, we can write the set $\{1,\dots,n\}$ as a disjoint union of maximally $G$-connected subsets $S_\kappa$ for $\kappa = 1, \ldots,\alpha$, where $\alpha < n$ and $|S_\kappa| \ge k_G \ge 2$. By~(\ref{bilinear}) we obviously have
$$
Q_u(u_i) = E_u''(u_i,u_i) = 0 \qquad \text{whenever $u_i \equiv 0$ in $\Omega$.}
$$
Hence we may, using (\ref{eq:u-i-A-ij-if-and-only-if}), write the inequality (\ref{C}) as 
\begin{equation}\label{C-1}
\sum_{\kappa \in \cI} \sum_{i \in S_\kappa} Q_u(u_i) \le C,
\end{equation}
where $\cI$ denotes the subset of indices $\kappa \in \{1,\dots,\alpha\}$ with $u_i \not \equiv 0$ in $\Omega$ for one (and therefore all) $i \in S_\kappa$. If $\cI = \varnothing$, then $u_i \equiv 0$ in $\Omega$ for all $i=1,\dots,n$, hence $u$ is constant and the claim is proved. So we may assume from now on that $\cI \not = \varnothing$, and then (\ref{C-1}) implies that for at least one $\kappa_* \in \cI$ we have
$$
\sum_{i \in S_{\kappa_*}} Q_u(u_i) \le \frac{C}{|\cI|}.
$$
Moreover, by definition of $k_G$, we have $k_*:=|S_{\kappa_*}| \ge k_G$. By Lemma~\ref{orthogonal-general-G} we know that $Q_u(u_i)$ takes the same value for every $i \in S_{\kappa_*}$, and therefore
\begin{equation}\label{smaller}
Q_u(u_i) \le \frac{C}{\, |\cI| \, k_* \,} \le 0 \qquad \text{for every $i \in S_{\kappa_*}$.}
\end{equation}
Since $u_i \in H^1(\Omega)$, this implies that $\lambda^N_1(u) \le 0$. Since the associated first Neumann eigenfunction~$\varphi_1 \in
H^1(\Omega)$ is unique up to normalization, and the operator $L_u$ is invariant under the transformations $A_{ij}$ for $i,j \in S_{\kappa_*}$, we must have
$\varphi_1(A_{ij}(x)) = \varphi_1(x)$ for $x \in \Omega$.
Taking Lemma~\ref{orthogonal-general-G} and Lemma~\ref{orthogonal-invariant} into account, we see that the linear space $W_{\! *} \subset H^1(\Omega)$ spanned by $\varphi_1$ and $u_i$ for $i \in S_{\kappa_*}$ has dimension $k_*+1$ and the property that $Q_u(v) \le 0$ for every $v \in
W_{\! *}$. By Poincar\'e's min-max characterization of the eigenvalues,
this and~(\ref{smaller}) imply
\begin{equation}\label{eq:-lambda-star-weak-inequality-1}
\lambda^N_{k_*+1}(u) \le \frac{C}{\, |\cI| \, k_* \,} \le 0.
\end{equation}
We note that a posteriori it follows from (\ref{eq:-lambda-star-weak-inequality-1}) and the simplicity of $\lambda^N_1(u)$ that $\lambda^N_1(u) <0$.

It now remains to prove the strict inequality $\lambda^N_{k_*+1}(u) < 0$, which then implies that $m^N(u) \ge k_* + 1 \ge k_G +1$, as claimed. We therefore assume, by contradiction, that $\lambda^N_{k_*+1}(u) = 0$, which by (\ref{eq:-lambda-star-weak-inequality-1}) also implies that $C=0$. Under such an assumption, we have $Q_u(v) \le 0 = \lambda^N_{k_* + 1}(u)$ for all $v \in W_{\! *}$: since $W_{\! *}$ is $(k_*+1)$-dimensional, it must contain an $L^2$-normalized eigenfunction~$\varphi_*$ of the operator~$L_u$ associated to the eigenvalue $\lambda^N_{k_*+1}(u)$. In particular, $\varphi_* \in C^{2,\alpha}(\overline \Omega)$ satisfies the
Neumann condition
$$
\frac{\, \partial \varphi_* \,}{\, \partial \nu \,} = 0\
\mbox{on~$\partial \Omega$.}
$$
Moreover, $\varphi_*$ must be a linear combination of the functions $u_1,\dots,u_n$ since it is $L^2$-orthogonal to the eigenfunction $\varphi_1$ which corresponds to a lower eigenvalue. However, since $C = 0$, the integral
\[
\int_{\partial \Omega}
\kappa_m(x) \, |\nabla u|^2 \, d\sigma
\]
vanishes by~(\ref{C}), and therefore 
the gradient $\nabla u$ (continuous up to the boundary) vanishes on the set
$$
K:= \{\, x \in \partial \Omega \::\: \kappa_m(x)>0 \,\}
,
$$
which is nonempty and relatively open in~$\partial \Omega$ by Remark~\ref{kappa-m-remark}(iv).
Hence $u_i \equiv 0$ on~$K$ for $i=1,\dots,n$ and therefore also the linear combination
$$
\varphi_* \equiv 0\
\mbox{on~$K$.}
$$%
However, since the outer derivative $\partial \varphi_*/\partial \nu$ vanishes as well at the boundary, and $\varphi_*$ satisfies the linear equation $-\Delta \varphi_* = (f'(u) + \lambda^N_{k_* + 1}) \, \varphi_*$ in~$\Omega$, we must have  $\varphi_* \equiv 0$ in~$\Omega$ by the boundary unique continuation principle (see for instance \cite[Corollary~4.1]{Choulli}).
Since this contradicts the choice of $\varphi_*$, we must have $\lambda^N_{n+1}<
0$, as required.
\end{proof}

\section{The case of origin symmetry}

The next result deals with the case when $\Omega$ is symmetric about the origin.

\begin{theorem}\label{origin-symmetric-domain}
Let\/~$\Omega$ be a convex bounded domain of class\/~$C^{2,\alpha}$ in\/~$\mathbb R^n$, $n \ge 2$ which satisfies
$$
\Omega = - \Omega = \{-x \::\: x \in \Omega\},
$$
and let\/ $u \in H^1(\Omega) \cap L^\infty(\Omega)$ be a nonconstant solution of the Neumann
problem\/~{\rm(\ref{Neumann-problem})}, with $f \in C^1(\mathbb R)$, satisfying $u(-x)=u(x)$ for $x \in \Omega$.
Then $m^N(u) \ge 2$.
\end{theorem}

Theorem~\ref{origin-symmetric-domain} immediately implies the following corollary.

\begin{corollary}
\label{hyperplane-symmetric}
Let\/ $\Omega$ be a convex bounded domain of class\/~$C^{2,\alpha}$ in\/~$\mathbb R^n$, and let\/ $u \in H^1(\Omega) \cap L^\infty(\Omega)$ be a nonconstant solution of the Neumann
problem\/~{\rm(\ref{Neumann-problem})}, with $f \in C^1(\mathbb R)$. Moreover, suppose that the domain\/ $\Omega$ and the solution\/~$u$ are symmetric in~$x_i$ for every $i \in \{\, 1, \ldots, n \,\}$. Then $m^N(u) \ge 2.$
\end{corollary}

For the proof of Theorem~\ref{origin-symmetric-domain} we need again an orthogonality property.

\begin{lemma}\label{orthogonal-origin-symmetric}
Let\/ $\Omega$, $u$ and\/~$f$ be as in Theorem~\ref{origin-symmetric-domain}. Moreover, let\/ $\varphi \in C^1(\overline \Omega)$ be a function with $\varphi(-x)=\varphi(x)$ for all\/ $x \in \Omega$, and let $i \in \{1,\dots,n\}$. Then we have
\begin{equation}\label{eq:q-u-orth-origin-symm-varphi}
  E_u''(u_i,\varphi)= \int_{\Omega}u_i(x) \, \varphi(x) \,dx= 0.
\end{equation}
\end{lemma}

\begin{proof}
By differentiating both sides of the equality $u(x)=u(-x)$ with respect to~$x_i$, we obtain $u_i(x) = - u_i(-x)$ for all $x \in \Omega$ and $i=1,\dots,n$. Moreover,
$$
\nabla u_i(x)= -\nabla_{\! x} \, u_i(-x) = \nabla u_i(-x) \qquad \text{for $x \in \Omega$.}
$$
Finally, the assumptions on $\varphi$ imply, as above, that
$\varphi_i(x)=-\varphi_i(-x)$ hence $\nabla \varphi(x) = -\nabla \varphi(-x)$.
Consequently, by the change of variable $x \mapsto -x$, we see that
\begin{gather*}
\int_{\Omega}u_i(x) \, \varphi(x) \,dx \,= \int_{\Omega}u_i(-x) \, \varphi(-x)\,dx = - \int_{\Omega}u_i(x) \, \varphi(x) \,dx,\\
\noalign{\medskip}
\int_{\Omega}f'(u(x)) \, u_i(x) \, \varphi(x) \, dx \,= \int_{\Omega}f'(u(-x)) \, u_i(-x) \, \varphi(-x)\,dx = -\int_{\Omega}f'(u(x)) \, u_i(x) \, \varphi(x) \,dx
\end{gather*}
and
$$
\int \nabla u_i(x) \cdot \nabla \varphi(x)\,dx \,= \int \nabla u_i(-x) \cdot \nabla \varphi(-x)\,dx = -\int \nabla u_i(x) \cdot \nabla \varphi(x)\,dx
$$
for $i=1,\dots,n$. Hence all three integrals must vanish, and thus (\ref{eq:q-u-orth-origin-symm-varphi}) follows.
\end{proof}

\begin{proof}[Proof of Theorem~\ref{origin-symmetric-domain}]
Let $\cJ$ be the subset of indices $i \in \{1,\dots,n\}$ with $u_i \not \equiv 0$ in~$\Omega$.
If $\cJ = \varnothing$, then $u_i \equiv 0$ in~$\Omega$ for all $i=1,\dots,n$, hence $u$ is constant and the the claim is proved. So we may assume that $\cJ \not = \varnothing$.
As in the proof of Theorem~\ref{general-G-invariant}, we sum~(\ref{representation}) over~$i$ and apply~(\ref{eq:convex-domains-general-inequality}) to find~(\ref{C}), which obviously reduces to
\[
\sum_{i \in \cJ} Q_u(u_i) \le C.
\]
Consequently, for at least one $i \in \cJ$ we must have
$$
Q_u(u_i) \le \frac{C}{\, |\cJ| \,} \le 0.
$$
Since $u_i \in H^1(\Omega)$, this inequality implies that $\lambda^N_1(u) \le 0$. Since the associated first Neumann eigenfunction~$\varphi_1 \in
H^1(\Omega)$ is unique up to normalization and the operator $L_u$ is invariant under the transformation $x \mapsto -x$, we must have
$$
\varphi_1(-x) = \varphi_1(x) \qquad \text{for $x \in \Omega$.}
$$
By Lemma~\ref{orthogonal-origin-symmetric}, the linear space $W_i \subset H^1(\Omega)$ spanned by $\varphi_1$ and $u_i$ has dimension~$2$ and the property that $Q_u(v) \le C/|\cJ|$ for every $v \in
W_i$. By Poincar\'e's min-max characterization of the eigenvalues,
this implies
\begin{equation}\label{eq:-lambda-star-weak-inequality-2}
\lambda^N_2(u) \le \frac{C}{\, |\cJ| \,} \le 0.
\end{equation}
It follows a posteriori from (\ref{eq:-lambda-star-weak-inequality-2}) and the simplicity of $\lambda^N_1(u)$ that $\lambda^N_1(u) <0$.
It remains to prove the strict inequality $\lambda^N_2(u) < 0$, which then implies that $m^N(u) \ge 2$, as claimed. We therefore assume, by contradiction, that $\lambda^N_2(u) = 0$, which by (\ref{eq:-lambda-star-weak-inequality-2}) also implies that $C=0$. By the same argument as in the proof of Theorem~\ref{general-G-invariant}, we then find an $L^2$-normalized eigenfunction $\varphi_2 \in W_i$ of the operator~$L_u$ associated to the eigenvalue $\lambda^N_2(u)=0$. In particular, $\varphi_2$~satisfies the Neumann condition
$$
\frac{\, \partial \varphi_2 \,}{\, \partial \nu \,} = 0\
\mbox{on~$\partial \Omega$.}
$$
Furthermore, $\varphi_2$ is $L^2$-orthogonal to the eigenfunction $\varphi_1$ which corresponds to a lower eigenvalue, and therefore $\varphi_2 = c \, u_i$ with some constant $c \in \R \setminus \{0\}$. Therefore the Neumann boundary condition
\[
\frac{\, \partial u_i \,}{\, \partial \nu \,} = 0
\]
is satisfied on~$\partial \Omega$. However, since $C = 0$, the gradient $\nabla u$ vanishes a.e.\ on the set
$$
K:= \{x \in \partial \Omega \::\: \kappa_m(x)>0\}
$$
by virtue of the definition of~$C$ in~(\ref{C}). In particular, the derivative~$u_i$ vanishes on~$K$, which is nonempty and relatively open in~$\partial \Omega$ by Remark~\ref{kappa-m-remark}(iv). Then, by the boundary unique continuation principle  (see for instance \cite[Corollary~4.1]{Choulli}), $u_i$~must vanish identically in~$\Omega$, contrary to our assumption $i \in \cJ$. Hence we must have $\lambda^N_{2}<
0$, as required.
\end{proof}

\section{On a class of nonsmooth domains}
\label{sec:class-nonsm-conv}

In the following, we fix $k \in \{\, 1, \ldots, n \,\}$ and let $\Omega_k = \prod_{i=1}^k I_i$ be the Cartesian product of $k$~open bounded intervals $I_i = (-a_i,a_i)$ centered at zero. In the case when $n - k \ge 1$, we consider $\Omega = \Omega_k \times \Omega'$, where $\Omega' \subset \R^{n-k}$ is a convex, bounded domain of class $C^{2,\alpha}$. 
If $k = n$ we define $\Omega = \Omega_n$, a symmetric rectangular solid. As before, we consider $f \in C^1(\R)$. 

Now we study solutions~$u$ of (\ref{Neumann-problem}) which are invariant for the group~$G$ generated by coordinate reflections in the first $k$ coordinates. In the case when $n - k \ge 1$, by even reflection along the faces of~$\Omega_k$ we may extend every weak solution $u \in H^1(\Omega) \cap L^\infty(\Omega)$ of~(\ref{Neumann-problem}) to a solution in the $C^{2,\alpha}$-regular domain $\R^k \times \Omega'$, which, by standard elliptic regularity, implies that $u \in C^{3,\alpha}_{\rm loc}(\Omega) \cap C^{2,\alpha}(\overline{\Omega})$. The same conclusion is reached if $k = n$.

Recall that the partial derivatives~$u_i$ satisfy the linearized equation~(\ref{linearized}). If, in particular, $i \le k$, then $u_i$ satisfies the mixed boundary conditions
\begin{equation}\label{eq:mixed-boundary-conditions}
u_i \equiv 0 \quad \text{on $A_i^- \cup A_i^+$,}\qquad \partial_\nu \, u_i \equiv 0 \quad \text{on $\partial \Omega \setminus \overline{(A_i^- \cup A_i^+)}$},
\end{equation}
where
$$
A_i^\pm =
\begin{cases}
I_1 \times \dots \times I_{i-1} \times \{\, \pm a_i \,\} \times I_{i+1} \times \dots \times I_k \times \Omega', &\mbox{if $k < n$;}
\\
\noalign{\medskip}
I_1 \times \dots \times I_{i-1} \times \{\, \pm a_i \,\} \times I_{i+1} \times \dots \times I_n, &\mbox{if $k = n$}.
\end{cases}
$$
This is due to the fact that on $A_i^\pm$ the outer normal is parallel to the coordinate vector~$e_i$, while in the (interior of the) remaining part of the boundary it is perpendicular to it, hence $\partial_\nu \, u_i = \partial_i \, u_\nu = 0$. This immediately implies
\begin{equation}\label{eq:hessian-v-i-nonsmooth}
Q_u(u_i) = \int_{\partial \Omega} u_i \, \frac{\, \partial u_i \,\,}{\, \partial\nu \,} \,d\sigma =0 \qquad \text{for $i=1,\dots,k$.}
\end{equation}

\begin{theorem}
  \label{theorem-nonsmooth-reflection}
Under the assumptions above, let $u$ be a $G$-invariant solution of\/ {\rm(\ref{Neumann-problem})} with $m^N(u) \le k$.
\begin{enumerate}\renewcommand{\labelenumi}{\rm\arabic{enumi}.}
  \item If\/ $m^N(u) = 0$, then $u$ is constant;
  \item if\/ $m^N(u) \ge 1$, then $u$ is constant in at least $k+1-m^N(u)$ coordinate directions.
\end{enumerate}
\end{theorem}

\begin{proof}
Suppose that $u$ is not constant.
We distinguish two cases. Case~1: if $u$ is constant in $x_1, \ldots, x_k$ then we must have $k < n$ and we may define $v \colon \Omega' \to \mathbb R$ by
\[
v(x_{k + 1}, \ldots, x_n)
=
u(x_1, \ldots, x_n)
.
\]
The definition is well posed because $u$ is independent of $x_1, \ldots, x_k$. The function~$v$ is a nonconstant solution of~(\ref{Neumann-problem}) in the domain $\Omega'$, and therefore $m^N(v) \ge 1$ by Theorem~\ref{quotation}. Hence $m^N(u) \ge 1$, which also implies $k + 1 - m^N(u) \le k$. Since we are assuming $u$ to be constant at least in the $k$ coordinate directions $x_1, \ldots, x_k$, Claim~2 is proved in the present case.

Case 2. Assume that for some  $\ell \in \{1,\dots,k\}$, there is a subset of $\ell$ coordinate directions in $\{e_1,\dots,e_k\}$ in which $u$ is not constant. Without loss of generality, we may then assume that $u_i \not \equiv 0$ in~$\Omega$ for $i=1,\dots,\ell$. Since each~$u_i$ solves the linearized equation~(\ref{linearized}), together with the boundary condition given in~(\ref{eq:mixed-boundary-conditions}), it follows by boundary unique continuation that $u_i$ cannot be a Neumann eigenfunction of the operator $-\Delta + f'(u)$ in~$\Omega$. Since $u_i$ is odd with respect to the $x_i$-variable and even in all variables $x_1,\dots,x_k$ different from $x_i$, using~(\ref{eq:hessian-v-i-nonsmooth}) we deduce that  
  \begin{align*}
  \mu^{(i)}&:=  \inf \Bigl\{\frac{Q_u(w)}{\, \|w\|_{L^2(\Omega)}^2 \,}\::\:w \in H^1(\Omega) \setminus \{\, 0 \,\},\:\text{$w$ odd in $x_i$, even in $x_j$, $j \in \{\, 1,\dots,k \,\} \setminus \{\, i \,\}$}\Bigr\}\\
  &<Q_u(u_i)=0,
  \end{align*}
and the infimum is attained by a Neumann eigenfunction $w_i$ of $-\Delta + f'(u)$ (corresponding to the eigenvalue $\mu^{(i)}$) which is odd in the $x_i$-variable and even in all variables $x_1,\dots,x_k$ different from $x_i$. Moreover, using again that $f'(u)$ is even in $x_1,\dots,x_k$, we see that the first Neumann eigenfunction $\phi_1$ of $-\Delta + f'(u)$ is also even in in $x_1,\dots,x_k$. Therefore, the Hessian $E''(u)$ is negative definite on the span of
  $\{\, \phi_1,w_1,\dots, w_\ell \,\}$, which is $\ell+1$-dimensional because the symmetries above show that the spanning functions are linearly independent. Hence $m^N(u) \ge \ell+1$, which implies $k + 1 - m^N(u) \le k-\ell$. Since we are assuming $u$ to be constant at least in the $k - \ell$ coordinate directions $x_{\ell + 1}, \ldots, x_k$, Claim~2 is proved in the present case, as well.

Finally, since any nonconstant solution~$u$ must fall either in Case~1 or in Case~2, Claim~1 also follows, and the proof is complete.
\end{proof}

\begin{corollary}
\label{corollary-rectangular-solid}  
Let\/ $k = n$, and let\/ $u$ be a nonconstant, $G$-invariant solution of\/~{\rm(\ref{Neumann-problem})}. Then $m^N(u) \ge 2$.
\end{corollary}

\begin{proof}
Assume, by contradiction, $m^N(u) \le 1 \le k$. Then, Theorem~\ref{theorem-nonsmooth-reflection} applies. In particular, Claim~1 prevents $m^N(u)$ from vanishing. However, since we are assuming $k = n$ and $u$ nonconstant, Claim~2 also excludes the possibility that $m^N(u) = 1$, and the corollary follows.
\end{proof}

\begin{remark}
  The estimate in Corollary~\ref{corollary-rectangular-solid} is optimal in general. To see this, let $\Omega= \Omega_n =(-\frac{\pi}{2},\frac{\pi}{2})^{n-1} \times (-\frac{s \pi}{2},\frac{s\pi}{2})$ for some $s>0$. By separation of variables, the Neumann eigenvalues of the Laplacian are then given by $k_1^2+\dots + k_{n-1}^2 + \frac{k_n^2}{s^2}$ with nonnegative integers $k_i$. If $s>2$, the first three Neumann eigenvalues are given by $\lambda^N_1=0,$ $\lambda^N_2=\frac{1}{s^2}$ and $\lambda^N_3= \frac{4}{s^2}$, while the eigenspace associated with $\lambda^N_3$ is spanned by $x \mapsto u(x)= \cos(\frac{2}{s}x_n)$. Hence $u$ is a $G$-invariant nonconstant solution of\/~{\rm(\ref{Neumann-problem})} for $f(u)= \lambda^N_3 u$ with Morse index $m^N(u)= 2$.
\end{remark}

We note another immediate corollary of Theorem~\ref{theorem-nonsmooth-reflection} which can be seen as an analogue of Corollary~\ref{coordinate-permutation-reflection-theorem} for the case of a hypercube.

\begin{corollary}
  \label{corollary-hypercube}
Let $k=n$ and $\Omega = \Omega_n = (-a,a)^n$ for some $a>0$, and let\/ $u$ be a nonconstant solution of\/~{\rm(\ref{Neumann-problem})} which is invariant under coordinate permutations and under reflection at coordinate hyperplanes. Then $m^N(u) \ge n+1$.   
\end{corollary}

\begin{proof}
If $m^N(u) \le n$, then $u$ is constant in at least one coordinate direction by Theorem~\ref{theorem-nonsmooth-reflection}. Since $u$ is invariant under coordinate permutations, it then follows that $u$ is constant.   
\end{proof}

Still in the case when $k = n$ we extend Theorem~\ref{origin-symmetric-domain}, which was proved for $C^{2,\alpha}$-domains, to the origin-symmetric domain $\Omega = \Omega_n$:

\begin{theorem}
  \label{theorem-nonsmooth-origin-symmetry}
Let\/ $\Omega = \Omega_n$, and let\/ $u$ be a nonconstant solution of\/~{\rm(\ref{Neumann-problem})} satisfying $u(-x)=u(x)$ for $x \in \Omega$. Then $m^N(u) \ge 2$.
\end{theorem}

\begin{proof}
Since $u$ is not constant, there exists $i \in \{\, 1,\dots,k \,\}$ such that $u_i$ is a nontrivial solution of the linearized equation~(\ref{linearized}) which satisfies the boundary conditions~(\ref{eq:mixed-boundary-conditions}). Hence, by boundary unique continuation, $u_i$ cannot be a Neumann eigenfunction of the operator $-\Delta + f'(u)$. Since, moreover, $u_i$ is odd with respect to the transformation $\tau \colon x \mapsto -x$, i.e., $u_i(-x)=-u_i(x)$ for $x \in \Omega$, we deduce that 
  $$
\mu^{(odd)}:=  \inf \Bigl\{\frac{\, Q_u(w) \,}{\, \|w\|_{L^2(\Omega)}^2 \,}\::\:w \in H^1(\Omega) \setminus \{\, 0 \,\},\:\text{$w$ odd with respect to $\tau$} \Bigr\}<Q_u(u_i)=0,
  $$
where the equality holds by virtue of~(\ref{eq:hessian-v-i-nonsmooth}).
The infimum is attained by a Neumann eigenfunction $w$ of $-\Delta + f'(u)$ corresponding to the eigenvalue $\mu^{(odd)}$. Of course, $w$~is odd with respect to~$\tau$. Moreover, using again that $f'(u)$ is even with respect to~$\tau$, we see that the first Neumann eigenfunction $\phi_1$ of $-\Delta + f'(u)$ is also even with respect to $\tau$. Therefore, the Hessian $E''_u$ is negative definite on the span of $\{\phi_1,w\}$, which is $2$-dimensional since the symmetries above show that these functions are linearly independent eigenfunctions. Hence $m^N(u) \ge 2$, as claimed.
\end{proof}

\section*{Acknowledgments}
\addcontentsline{toc}{section}{Acknowledgments}
The first author is a member of the Grup\-po Na\-zio\-na\-le per l'A\-na\-li\-si Ma\-te\-ma\-ti\-ca, la Pro\-ba\-bi\-li\-t\`a e le loro Ap\-pli\-ca\-zio\-ni (\href{https://www.altamatematica.it/gnampa/}{GNAMPA}) of the Isti\-tu\-to Na\-zio\-na\-le di Alta Ma\-te\-ma\-ti\-ca (\href{https://www.altamatematica.it/}{INdAM}), and is partially supported by the research project {\em Partial Differential Equations and their role in understanding natural phenomena}, CUP F23C25000080007, funded by \href{https://www.fondazionedisardegna.it/}{Fondazione di Sardegna}, annuity 2023.

\section*{Data Availability} No datasets were generated or used in the preparation of this manuscript.

\section*{Competing Interests} The authors declare that they have no competing interests.

\section*{AI Usage Statement} No AI tools were used in the preparation, writing and completion of this manuscript.

\end{document}